\documentclass[runningheads]{llncs}
\usepackage[T1]{fontenc}
\usepackage[colorlinks=true,linkcolor=blue,citecolor=blue,urlcolor=blue]{hyperref}

\usepackage{newtxtext}       %
\usepackage[varvw]{newtxmath}       

\usepackage{graphicx}
\begin{document}
\title{Strong averaging in H\"older norms for SDEs driven by fractional Brownian motion}
%
%
\author{Guiling Long\inst{1}}
\authorrunning{G. Long}
%
\institute{School of Mathematics and Statistics, Hainan University, Haikou 570228, Hainan, China \\
\email{997473@hainanu.edu.cn}}
\maketitle              
\begin{abstract}
We study the strong averaging principle for a coupled slow--fast system whose slow component is driven by fractional Brownian motion with Hurst parameter $H\in(1/2,1)$. The fractional stochastic integral is understood in the Young sense. Under some proper assumptions on the coefficients, we establish strong convergence of order $1/2$ in $L^p(\Omega;C^\theta([0,T]))$ for every finite $p\geq2$ and
$\theta\in(0,1/2)$. The sewing lemma is used to obtain $L^p$-estimation for Young integrals. Combining with the Poisson equation approach, the averaging principle is proved.


\end{abstract}
%
%
%


\section{Introduction}
\label{sec:introduction}

Stochastic systems with separated time scales arise when a slowly evolving variable interacts with a rapidly fluctuating environment. The averaging principle provides an effective description of the slow component by replacing the fast dependence with an average against the invariant law of the frozen fast dynamics. Since the pioneering work of Khasminskii~\cite{Khasminskii1968}, both qualitative convergence~\cite{CF09,Cerrai09,LRSS20} and quantitative error estimates~\cite{Brehier12,RX21} have been studied extensively.

In addition to the time discretization method, the Poisson equation approach has been shown to be a powerful tool for establishing averaging principles and analyzing convergence rates. The main idea is to represent the averaging error in terms of the solution to an associated Poisson equation, usually referred to as the corrector. Pardoux and Veretennikov~\cite{PardouxVeretennikov2001} develop this approach in the context of diffusion approximation.  Using the Poisson equation approach, R\"ockner, Sun and Xie~\cite{RocknerSunXie2021} establish the strong convergence order $1/2$ for slow--fast McKean-Vlasov stochastic differential equations. Liu and Long~\cite{LiuLong2025} derive a criterion for strong convergence in H\"older norm using the Garsia--Rodemich--Rumsey inequality. By combining this criterion with the Poisson equation approach, \cite{LiuLong2025} obtains a strong convergence rate of order $1/2-\beta$ in the $\theta$-H\"older norm for slow--fast stochastic differential equations, where $0<\theta<\beta<1/2$. 

When the slow component is driven by fractional Brownian motion (fBM), the temporal correlations of the noise and the lack of the semimartingale property produce additional difficulties in the analysis of the averaging error. In particular, the classical It\^o calculus is no longer directly applicable to the fractional noise term. For fBM with Hurst parameter $H>1/2$, the H\"older regularity of its sample paths allows for a pathwise treatment of stochastic integration under suitable regularity conditions. Several processing of stochastic integration have been employed in the study of averaging principles for such systems.

Hairer and Li~\cite{HairerLi2020} apply the stochastic sewing lemma to establish averaging principle in probability in H\"older spaces for systems driven by fBM, allowing the diffusion coefficient of the slow component to depend on the fast variable. \cite{HairerLi2020} construct the fractional stochastic integral as the sum of a Riemann--Stieltjes integral and a Wiener integral, which coincides with the Young integral under suitable conditions. Using a similar framework for fractional stochastic integration, Li and Sieber~\cite{LiSieber2022} investigate slow--fast systems in which both components are driven by fBM and establish convergence in probability in H\"older spaces. For mixed slow--fast systems driven by fractional and standard Brownian motions, Pei, Inahama and Xu~\cite{PeiInahamaXu2023} interpret the integral with respect to fBM as a generalized Riemann--Stieltjes integral and established a mean-square averaging principle via the time discretization method. More recently, Yang and Xu~\cite{YangXu2026} investigate the central limit theorem for slow--fast systems involving fBM. Interpreting the fractional stochastic integral in the Wiener--Young sense, \cite{YangXu2026} establish weak convergence by combining the Poisson equation approach with the stochastic sewing lemma.

In fBM noise setting, results mentioned above are all about qualitative analysis  without convergence rate. Quantitative averaging principles for systems driven by fBM have also attracted increasing attention. Bourguin, Gailus and Spiliopoulos~\cite{Bourguin2021} consider mixed slow--fast systems in which the slow component is perturbed by small noise. By interpreting the fractional stochastic integral as divergence integral and employing tools from Malliavin calculus, \cite{Bourguin2021} obtains quantitative $L^p(\Omega)$ estimates for the averaging error uniformly in time over finite intervals. Zhang et al.~\cite{ZTQ2025} study slow--fast McKean--Vlasov stochastic differential equations driven by fBM, where the diffusion coefficient associated with the fractional noise depends only on the distribution of the slow component. Using the time discretization method, \cite{ZTQ2025} establish strong convergence rate of order $1/3$ in the mean-square sense.

An important aspect of quantitative averaging is the choice of the norm in which the averaging error is measured. In the literature on averaging principles, strong convergence is commonly studied in terms of pointwise $L^p$ convergence uniformly in time~\cite{RSXHolder,GSX2025}, $L^p$ convergence in the uniform norm~\cite{DSXZ2018,LRSX2023,GSX2025}, and $L^p$ convergence in H\"older norms~\cite{LiuLong2025,HMSX26}. Among these, convergence in H\"older norms is the strongest. While pointwise moment estimates and uniform error estimates provide quantitative information on the magnitude of the averaging error, convergence in temporal H\"older norms also captures its temporal regularity. This distinction is particularly relevant for systems driven by fBM, since the continuity estimates for Young integrals naturally involve H\"older norms of the integrands. It is therefore natural to ask whether the strong convergence rate of order $1/2$ can be achieved in temporal H\"older norms for slow--fast systems driven by fBM.

Motivated by this question, we investigate the strong averaging principle for a class of slow--fast stochastic differential equations in which the slow component is driven by fBM with Hurst parameter $H\in(1/2,1)$ and the fast component is driven by a standard Brownian motion. The diffusion coefficient of
the slow component depends only on the slow variable, and the integral with respect to fBM is understood in the Young sense. Under suitable assumptions on the
coefficients, we establish that, for every $p\geq 2$ and $\theta\in(0,1/2)$,
\begin{equation*}
\mathbb{E}
\left\|X^{\varepsilon}-\bar X\right\|_
{C^{\theta}([0,T];\mathbb{R}^{n})}^{p}
\leq C\varepsilon^{p/2},
\end{equation*}
where $X^{\varepsilon}$ denotes the slow component, $\bar X$ is the solution to the corresponding averaged equation, and $C$ is a positive constant independent of $\varepsilon$. In particular, the convergence rate is preserved throughout the range $\theta\in(0,1/2)$.

The proof relies on a combination of the Poisson equation approach, the sewing lemma in $L^p(\Omega)$, and pathwise stability estimates for Young differential equations. More precisely, the Poisson equation associated with the frozen fast dynamics allows us to decompose the accumulated averaging error into several terms that can be estimated separately.  A key difficulty arises from the $L^p$-estimate of fractional stochastic integral. To overcome this difficulty, we apply the sewing lemma in $L^p(\Omega)$ to obtain quantitative increment estimates for this integral. These estimates, together with the Kolmogorov continuity theorem, yield a convergence rate of order $1/2$ for the accumulated averaging error in H\"older norms. Finally, a pathwise stability estimate for the averaged Young equation enables us to transfer this rate to the difference between the slow component and the solution to the averaged equation.

We would like to mention that He et al.~\cite{HMSX26} have recently established a strong averaging principle with the same convergence rate of order $1/2$ in H\"older norms. However, the assumptions and proof strategies differ in several respects. In particular, the uniform ellipticity condition imposed on the
diffusion coefficient of the fast component in~\cite{HMSX26} is not required in the present work. Moreover, $f(x,0)$ is allowed to grow at most linearly
in $x$, whereas it is assumed to be uniformly bounded in~\cite{HMSX26}. On the other hand, we impose a stronger dissipation condition on the fast dynamics and additional regularity assumptions involving second-order derivatives of the coefficients.

As for the proof, although both works employ the Poisson equation approach, He et al.~\cite{HMSX26} combine it with a time discretization procedure in which the slow variable is frozen on each subinterval when applying It\^o's formula to the corrector. In the present work, we apply the mixed It\^o--Young formula directly to the corrector along the coupled slow--fast process and employ the deterministic sewing lemma in the Banach space $L^p(\Omega)$ to estimate the resulting fractional stochastic integral. Furthermore, while the argument in~\cite{HMSX26} relies on the linearization of the error equation and estimates for the fundamental solution matrices of linear Young equations, our approach is based on a pathwise stability estimate for nonlinear Young equations under additive perturbations. This enables us to derive the desired convergence rate without estimating weighted fluctuation integrals.

\section{Notations and main result}
In this section, we introduce some common notations, then state assumptions and main result.

For a random variable $\xi$, write
\[
\|\xi\|_{L^q}
:=\bigl(\mathbb E|\xi|^q\bigr)^{1/q}.
\]
For an interval $J\subset[0,T]$, $\theta\in(0,1)$ and a continuous path $z$, write
\begin{equation*}
    [z]_{\infty;J}:=\sup_{t\in J}|z_t|,
\end{equation*}
\[
[z]_{\theta;J}
:=
\sup_{\substack{s,t\in J\\s<t}}
\frac{|z_t-z_s|}{|t-s|^\theta},
\]
\[
\|z\|_{C^\theta([0,T])}
:=[z]_{\infty;[0,T]}+[z]_{\theta;[0,T]}.
\]
For $r\ge1$, let
\[
V_r(z;J)
:=
\left(
\sup_{\Pi}
\sum_{[u,v]\in\Pi}|z_v-z_u|^r
\right)^{1/r}
\]
denote the $r$-variation seminorm, where the supremum is taken over all finite partitions of $J$.

In this paper, we consider the following multi-scale SDEs driven by mixed noise:
\begin{equation}\label{mixstrongAPmodel}
\begin{cases}
dX_{t}^{\varepsilon}=b(X_{t}^{\varepsilon},Y_{t}^{\varepsilon})dt + \sigma(X_{t}^{\varepsilon})dB^{H}_{t},\\
dY_{t}^{\varepsilon}=\dfrac{1}{\varepsilon}f(X_{t}^{\varepsilon},Y_{t}^{\varepsilon})dt + \dfrac{1}{\sqrt{\varepsilon}}g(X_{t}^{\varepsilon},Y_{t}^{\varepsilon})dW_{t},\\
X_{0}^{\varepsilon}=x_0\in\mathbb{R}^{n},\quad Y_{0}^{\varepsilon}=y_0\in\mathbb{R}^{m},
\end{cases}
\end{equation}
where $B^H$ is the fractional Brownian motion in $\mathbb R^d$ with Hurst parameter $H\in(1/2,1)$, and $W$ is a standard Brownian motion in $\mathbb R^e$ independent of $B^H$.
The term $dB^{H}$ is understood in the sense of Young integrals.
We aim to obtain the strong averaging principle for \eqref{mixstrongAPmodel} in H\"{o}lder spaces.


We assume that there exist constants $C,\gamma>0$ such that the following conditions hold for all $x_{i}\in \mathbb{R}^{n}$,$y_{i} \in \mathbb{R}^{m} $ $(i=1,2)$.\\
\textbf{A1 (Continuous)}.
\begin{equation*}
|b(x_{1},y_{1})-b(x_{2},y_{2})|+\|\sigma(x_{1})-\sigma(x_{2})\|\leq C(|x_{1}-x_{2}|+|y_{1}-y_{2}|),
\end{equation*}
\begin{equation*}
|f(x_{1},y_{1})-f(x_{2},y_{2})|+\|g(x_{1},y_{1})-g(x_{2},y_{2})\|\leq C(|x_{1}-x_{2}|+|y_{1}-y_{2}|).
\end{equation*}
Moreover,
\[
\sigma\in C_b^2(\mathbb R^n;\mathbb R^{n\times d}),
\]
where $C_b^2$ denotes the space of twice continuously differentiable functions whose values and derivatives up to order two are bounded.\\
\textbf{A2 (Dissipation)}.
\begin{equation*}
2\left<f(x,y_{1})-f(x,y_{2}),y_{1}-y_{2}\right>+3\|g(x,y_{1})-g(x,y_{2})\|^{2}\leq -\gamma|y_{1}-y_{2}|^{2}.
\end{equation*}
Moreover, for any $p\geq2$, there exist $\kappa_{p}, C_{p}>0$ such that
\begin{equation*}
2\left<f(x,y),y\right>+(p-1)\|g(x,y)\|^{2}\leq -\kappa_{p}|y|^{2}+C_{p}(1+|x|^{2}).
\end{equation*}
\textbf{A3 (Conditions on partial derivatives).} For any $(x,y)\in\mathbb{R}^{n}\times\mathbb{R}^{m}$, the first-order partial derivatives $\partial_{x}b(x,y)$ and $\partial_{y}b(x,y)$ exist, the second-order partial derivatives $\partial_{xx}^{2}b(x,y)$, $\partial_{xy}^{2}b(x,y)$ and $\partial_{yy}^{2}b(x,y)$ exist. Moreover, $\partial_{xy}^{2}b(x,y)$, $\partial_{yy}^{2}b(x,y)$ are uniformly bounded and
\begin{align}
\sup\limits_{x\in\mathbb{R}^{n}}[&\|\partial_{xx}^{2}b(x,y_{1})-\partial_{xx}^{2}b(x,y_{2})\|+\|\partial_{xy}^{2}b(x,y_{1})-\partial_{xy}^{2}b(x,y_{2})\|\nonumber\\
&+\|\partial_{yy}^{2}b(x,y_{1})-\partial_{yy}^{2}b(x,y_{2})\|]\leq C|y_{1}-y_{2}|.\nonumber
\end{align}
Furthermore, if $b$ is replaced by $f$ and $g$, the properties stated above also hold, and
\begin{equation*}
\sup\limits_{(x,y)\in\mathbb{R}^{n}\times\mathbb{R}^{m}}\max\left\{\|\partial_{xx}^{2}f(x,y)\|, \|\partial_{xx}^{2}g(x,y)\|\right\}\leq C.
\end{equation*}

\begin{remark}\label{slowcoLineargrowth}
    Condition \textbf{A1} implies that there exists constant $C>0$ such that the following holds for all $x\in\mathbb{R}^{n}$, $y \in \mathbb{R}^{m} $,
    \begin{equation*}
|b(x,y)|+\|\sigma(x)\|\leq C(1+|x|+|y|).
\end{equation*}
\end{remark}

The main result about strong averaging principle with convergence rate to system \eqref{mixstrongAPmodel} is stated as follows.
\begin{theorem}\label{mixAPmain}
Suppose that the conditions \textup{\textbf{A1}-\textbf{A3}} hold, then for any $p\in[2,\infty)$ and $\theta\in(0,\frac{1}{2})$, we have
\begin{equation}\label{mixAPre}
\mathbb{E}\|X^{\varepsilon}-\bar{X}\|_{C^\theta([0,T])}^{p}\leq C_{p,\theta,T}\varepsilon^{p/2}.
\end{equation}
Here $\bar{X}$ is the solution of the following averaged equation
\begin{equation*}
\begin{cases}
d\bar{X}_{t}=\bar{b}(\bar{X}_{t})dt + \sigma(\bar{X}_{t})dB^{H}_{t},\\
\bar{X}_{0}=x_0,
\end{cases}
\end{equation*}
where $\bar{b}(x)=\int_{\mathbb{R}^{m}}b(x,y)\nu^{x}(dy)$ and $\nu^{x}$ denotes the unique invariant measure of the following frozen equation (for fixed $x$),
\begin{equation}\label{frozeneq}
\begin{cases}
dY_{t}=f(x,Y_{t})dt+g(x,Y_{t})d\tilde{W_{t}},\\
Y_{0}=y_0\in\mathbb{R}^{m},
\end{cases}
\end{equation}
where $\{\tilde{W_{t}}\}_{t\geq0}$ is an $e$-dimensional Brownian motion on another complete probability space $(\tilde{\Omega},\tilde{\mathscr{F}},\tilde{\mathbb{P}})$.
\end{theorem}
\begin{remark}
Conditions \textbf{A1-A2} imply that the averaged drift $\bar b$ is globally Lipschitz. In particular, there exists a constant $C>0$ such that for any $x_1,x_2\in\mathbb R^n$,
\[
|\bar b(x_1)-\bar b(x_2)|
\le C|x_1-x_2|.
\]
\end{remark}

\section{Proof of averaging principle}
In order to prove our main result Theorem \ref{mixAPmain}, we derive some estimates first. The following lemma is about uniform bound w.r.t. $\varepsilon\in(0,1)$ for $p$-moment of the solution $(X_{t}^{\varepsilon}, Y_{t}^{\varepsilon})$ to system \eqref{mixstrongAPmodel}.
\begin{lemma}\label{lem:uniform-moments}
Under the assumptions \textup{\textbf{A1}-\textbf{A2}}, for any $\varepsilon\in(0,1)$ and $p\in[1,\infty)$, there exists a constant $C_{T,p,H}>0$ such that
\begin{equation}\label{4e1}
\mathbb{E}\sup\limits_{t\in[0,T]}|X_{t}^{\varepsilon}|^{p}\leq C_{T,p,H},
\end{equation}
\begin{equation}\label{4e2}
\sup\limits_{t\in[0,T]}\mathbb{E}|Y_{t}^{\varepsilon}|^{p}\leq C_{T,p,H}.
\end{equation}
\end{lemma}
\begin{proof}
It suffices to prove the estimates for $p>4$, since the case for $p\in[1,4]$ can be obtained by higher moment estimates using Lyapunov's inequality. 

Fix $\beta\in(1/2,H)$ and set
\[
r=\frac1\beta\in(1,2),
\qquad
K=[B^H]_{\beta;[0,T]},
\qquad
M_\sigma=\|\sigma\|_\infty,
\qquad
L_\sigma=\|D\sigma\|_\infty.
\]
Since $\beta<H$, the random variable $K$ has finite moments of every positive order.

We first establish a pathwise estimate for the slow component. For every interval $J=[a,c]\subset[0,T]$,
\begin{equation*}
V_r(B^H;J)\le K|J|^\beta.
\end{equation*}
Indeed, for any partition $\Pi$ of $J$, the identity $\beta r=1$ yields
\[
\sum_{[u,v]\in\Pi}|B_v^H-B_u^H|^r
\le K^r\sum_{[u,v]\in\Pi}|v-u|
=K^r|J|.
\]

The Young-Loeve inequality in variation form (see e.g. \cite[Theorem~6.8]{FrizVictoir2010}) gives
\begin{align*}
V_r\left(
\int_a^\cdot \sigma(X_u^\varepsilon)\,dB_u^H;J
\right)
\leq&C_r\left(\|\sigma\|_\infty+V_r(\sigma(X^\varepsilon);J)\right)V_r(B^H;J)\notag\\
\le&
C_r\left(
M_\sigma+
L_\sigma V_r(X^\varepsilon;J)
\right)V_r(B^H;J).
\end{align*}
By the monotonicity of $\ell^p$-norms, for $r>1$,
\begin{equation*}
   \left(
\sum_{[u,v]\in\Pi}
\left|
\int_u^v b(X_s^\varepsilon,Y_s^\varepsilon)\,ds
\right|^r
\right)^{1/r}\leq \int_J|b(X_u^\varepsilon,Y_u^\varepsilon)|\,du.
\end{equation*}
So,
\[
V_r\left(
\int_a^\cdot b(X_u^\varepsilon,Y_u^\varepsilon)\,du;J
\right)
\le
\int_J|b(X_u^\varepsilon,Y_u^\varepsilon)|\,du.
\]
Consequently,
\begin{align}
V_r(X^\varepsilon;J)
\le{}&
\int_J|b(X_u^\varepsilon,Y_u^\varepsilon)|\,du
+C_rM_\sigma K|J|^\beta+
C_rL_\sigma K|J|^\beta V_r(X^\varepsilon;J).
\label{eq:local-variation-pre}
\end{align}

Choose a deterministic $c\in(0,1]$ sufficiently small that
\[
C_rL_\sigma c^\beta\le\frac12,
\]
and define
\[
h=c(1+K)^{-1/\beta}.
\]
For every $J$ with $|J|\le h$, the last term in \eqref{eq:local-variation-pre} can be absorbed into the left-hand side. Thus,
\begin{equation}\label{eq:local-variation}
V_r(X^\varepsilon;J)
\le
2\int_J|b(X_u^\varepsilon,Y_u^\varepsilon)|\,du
+
2C_rM_\sigma K|J|^\beta.
\end{equation}

Let
\[
N=\max\{1,\lceil T/h\rceil\},
\qquad
\ell=T/N.
\]
Partition $[0,T]$ into $N$ intervals of length $\ell$. Applying \eqref{eq:local-variation} on successive intervals, including a possible final partial interval, it follows that, for every $t\in[0,T]$,
\begin{align*}
S_t^\varepsilon
:=
\sup_{u\in[0,t]}|X_u^\varepsilon|
\le{}&
|x_0|
+
2\int_0^t|b(X_u^\varepsilon,Y_u^\varepsilon)|\,du
+
C K N\ell^\beta.
\end{align*}
Since $N\le1+T/h$,
\[
K N\ell^\beta
=
KT^\beta N^{1-\beta}
\le C_TK(1+h^{-1})^{1-\beta}
\le C_T(1+K^{1/\beta}).
\]
The linear growth of $b$  implies
\[
S_t^\varepsilon
\le
C_T(1+|x_0|+K^{1/\beta})
+
C\int_0^t S_u^\varepsilon\,du
+
C\int_0^t|Y_u^\varepsilon|\,du.
\]
By Gronwall's inequality,
\begin{equation*}
S_t^\varepsilon
\le
C_T\left(
1+|x_0|+K^{1/\beta}
+
\int_0^t|Y_u^\varepsilon|\,du
\right).
\end{equation*}
Taking the $p$-th moment and using H\"older's inequality, we obtain
\begin{equation}\label{eq:slow-moment-pre}
F_p(t)
:=
\mathbb E(S_t^\varepsilon)^p
\le
C_{p,T,H}(1+|x_0|^p)
+
C_{p,T}\int_0^t
\mathbb E|Y_u^\varepsilon|^p\,du.
\end{equation}

We next estimate the fast component. Applying It\^{o}'s formula, we have
\begin{align*}
\mathbb{E}|Y_t^\varepsilon|^p &= |y_0|^p + \mathbb{E}\int_0^t p|Y_u^\varepsilon|^{p-2} \left\langle \frac{1}{\varepsilon}f(X_u^\varepsilon, Y_u^\varepsilon), Y_u^\varepsilon \right\rangle du + \mathbb{E}\int_0^t \frac{p}{2}|Y_u^\varepsilon|^{p-2} \left\| \frac{1}{\sqrt{\varepsilon}}g(X_u^\varepsilon, Y_u^\varepsilon) \right\|^2 du \\
&\quad + \mathbb{E}\int_0^t \frac{p(p-2)}{2}|Y_u^\varepsilon|^{p-4} \left| (Y_u^\varepsilon)^T \frac{1}{\sqrt{\varepsilon}}g(X_u^\varepsilon, Y_u^\varepsilon) \right|^2 du \\
&\quad + \mathbb{E}\int_0^t p|Y_u^\varepsilon|^{p-2} \left\langle \frac{1}{\sqrt{\varepsilon}}g(X_u^\varepsilon, Y_u^\varepsilon)dW_u, Y_u^\varepsilon \right\rangle \\
&= |y_0|^p + \mathbb{E}\int_0^t p|Y_u^\varepsilon|^{p-2} \left\langle \frac{1}{\varepsilon}f(X_u^\varepsilon, Y_u^\varepsilon), Y_u^\varepsilon \right\rangle du + \mathbb{E}\int_0^t \frac{p}{2}|Y_u^\varepsilon|^{p-2} \left\| \frac{1}{\sqrt{\varepsilon}}g(X_u^\varepsilon, Y_u^\varepsilon) \right\|^2 du \\
&\quad + \mathbb{E}\int_0^t \frac{p(p-2)}{2}|Y_u^\varepsilon|^{p-4} \left| (Y_u^\varepsilon)^T \frac{1}{\sqrt{\varepsilon}}g(X_u^\varepsilon, Y_u^\varepsilon) \right|^2 du \\
&\le \frac{p}{2\varepsilon} \mathbb{E} \int_0^t |Y_u^\varepsilon|^{p-2} \left[ -\kappa_p |Y_u^\varepsilon|^2 + C_p(1+|X_u^\varepsilon|^2) \right] du \\
&= \frac{p}{2\varepsilon} \mathbb{E} \int_0^t (-\kappa_p |Y_u^\varepsilon|^p + C_p |Y_u^\varepsilon|^{p-2} + C_p |X_u^\varepsilon|^2 |Y_u^\varepsilon|^{p-2}) du\\
&\le \frac{p}{2\varepsilon} \mathbb{E} \int_0^t (-\kappa_p |Y_u^\varepsilon|^p + \kappa_1^* |Y_u^\varepsilon|^p + C_p+ \kappa_2^* |Y_u^\varepsilon|^p + C_p |X_u^\varepsilon|^p) du.
\end{align*}

The dissipation condition \textbf{A2} is used in third step. Young's inequality is used in the last step and \(-\kappa_p + \kappa_1^* + \kappa_2^* \doteq -\kappa^* < 0\). Therefore,
\begin{align*}
\mathbb{E}|Y_t^\varepsilon|^p &\le -\frac{p\kappa^*}{2\varepsilon} \mathbb{E} \int_0^t |Y_u^\varepsilon|^p du + \frac{C_p}{\varepsilon} \int_0^t \left(\mathbb{E} \sup_{u \in [0,s]} |X_u^\varepsilon|^p + C_p\right) ds.
\end{align*}

According to Gronwall's lemma,
\begin{align}\label{fastYEst}
\mathbb{E}|Y_t^\varepsilon|^p &\le C_{T,p} \left( \mathbb{E} \sup_{u \in [0,t]} |X_u^\varepsilon|^p + 1 \right).
\end{align}

Combining \eqref{eq:slow-moment-pre} and \eqref{fastYEst}, we can get \eqref{4e1}. And the estimation \eqref{4e2} is obtained by \eqref{fastYEst} and \eqref{4e1}. The proof is completed.
\end{proof}

We need the following H\"older seminorm estimate of slow process.
\begin{lemma}\label{lem:slow-holder-moments}
Under the assumptions of Lemma \ref{lem:uniform-moments},
for every $\beta\in(1/2,H)$ and every $p\ge2$,
\begin{equation}\label{eq:slow-holder-moments}
\sup_{\varepsilon\in(0,1)}
\mathbb E[X^\varepsilon]_{\beta;[0,T]}^p<\infty.
\end{equation}
\end{lemma}

\begin{proof}
Retain the notation $K$ , $h$ and $S_T^\varepsilon$ from the proof of
Lemma \ref{lem:uniform-moments}.
Choose $q>1/(1-\beta)$ and define
\[
D_q^\varepsilon
=
\left(
\int_0^T
|b(X_u^\varepsilon,Y_u^\varepsilon)|^q\,du
\right)^{1/q}.
\]
For $0\le s<t\le T$ with $t-s\le h$,
\eqref{eq:local-variation} and H\"older's inequality imply
\[
|X_t^\varepsilon-X_s^\varepsilon|
\le
2D_q^\varepsilon|t-s|^{1-1/q}
+
C K|t-s|^\beta.
\]
Since $1-1/q>\beta$,
\[
\frac{|X_t^\varepsilon-X_s^\varepsilon|}{|t-s|^\beta}
\le
C_{T,q,\beta}D_q^\varepsilon+CK.
\]
If $t-s>h$, then
\[
\frac{|X_t^\varepsilon-X_s^\varepsilon|}{|t-s|^\beta}
\le
2h^{-\beta}S_T^\varepsilon
\le C(1+K)S_T^\varepsilon.
\]
Consequently,
\begin{equation}\label{eq:holder-path-bound}
[X^\varepsilon]_{\beta;[0,T]}
\le
C\left(
D_q^\varepsilon+K+(1+K)S_T^\varepsilon
\right).
\end{equation}

The linear growth of $b$ and
Lemma \ref{lem:uniform-moments} imply
\[
\sup_{\varepsilon\in(0,1)}
\mathbb E(D_q^\varepsilon)^p<\infty.
\]
Moreover, by Cauchy--Schwarz inequality,
\[
\mathbb E\left[(1+K)^p(S_T^\varepsilon)^p\right]
\le
\left(\mathbb E(1+K)^{2p}\right)^{1/2}
\left(\mathbb E(S_T^\varepsilon)^{2p}\right)^{1/2}.
\]
The right-hand side is bounded uniformly in $\varepsilon$.
Thus, taking moments in \eqref{eq:holder-path-bound} proves
\eqref{eq:slow-holder-moments}.
\end{proof}

Now, we apply Lemma \ref{lem:uniform-moments} and Lemma \ref{lem:slow-holder-moments} to get the estimate of time increment for $X^\varepsilon$ and $Y^\varepsilon$.
\begin{lemma}\label{lem:time-increments}
Under the assumptions of Lemma \ref{lem:uniform-moments},
for every $p\ge2$ and $0\le s<t\le T$,
\begin{equation}\label{eq:slow-time-increment}
\mathbb E|X_t^\varepsilon-X_s^\varepsilon|^p
\le
C_{T,p,H}
\left(|t-s|^p+|t-s|^{pH}\right),
\end{equation}
and\begin{equation}\label{eq:fast-time-increment}
\mathbb E|Y_t^\varepsilon-Y_s^\varepsilon|^p
\le
C_{T,p,H}
\left(
\varepsilon^{-p}|t-s|^p
+
\varepsilon^{\frac{-p}{2}}|t-s|^{\frac{p}{2}}
\right).
\end{equation}
\end{lemma}
\begin{proof}
It follows from \eqref{mixstrongAPmodel} that
\begin{align*}
\mathbb{E}|X_{t}^{\varepsilon}-X_{s}^{\varepsilon}|^{p}
\leq&C_p\mathbb{E}\left|\int_s^t b(X_u^\varepsilon,
Y_u^\varepsilon)\,du\right|^p+C_p\mathbb{E}\left|\int_s^t \sigma(X_u^\varepsilon)\,dB_u^H\right|^p\\
=:&C_p\sum_{i=1}^2 J_i.
\end{align*}

By \eqref{4e1} and \eqref{4e2},
\begin{align}\label{J1est}
    J_1\leq& C_p|t-s|^{p-1}\cdot\mathbb{E}\int_s^t\left(1+|X_{u}^{\varepsilon}|^p+|Y_{u}^{\varepsilon}|^p\right)du\nonumber\\\nonumber
    \leq&C_p|t-s|^{p}\cdot\left(1+\mathbb{E}\sup\limits_{t\in[0,T]}|X_{t}^{\varepsilon}|^{p}+\sup\limits_{t\in[0,T]}\mathbb{E}|Y_{t}^{\varepsilon}|^{p}\right)\\
    \leq&C_{T,p, H}|t-s|^{p}.
\end{align}

Now, we begin to estimate $J_2$. Fix $\beta\in(1/2,H)$ and write $\Delta=t-s$.
The Young-Loeve inequality gives
\begin{align}
&\left|
\int_s^t\sigma(X_u^\varepsilon)\,dB_u^H
\right|
\le M_\sigma|B_t^H-B_s^H|+
C_\beta L_\sigma
[X^\varepsilon]_{\beta;[s,t]}
[B^H]_{\beta;[s,t]}
\Delta^{2\beta}.
\label{eq:local-young-increment}
\end{align}

By stationary increments and self-similarity,
\[
\{B_{s+\Delta v}^H-B_s^H:0\le v\le1\}
\overset{\mathrm{law}}=
\{\Delta^H B_v^H:0\le v\le1\}.
\]
It follows that, for every $q\ge1$,
\begin{equation}\label{eq:local-fbm-holder-scaling}
\left\|[B^H]_{\beta;[s,t]}\right\|_{L^q(\Omega)}
=
\Delta^{H-\beta}
\left\|[B^H]_{\beta;[0,1]}\right\|_{L^q(\Omega)}.
\end{equation}
Also,
\[
\|B_t^H-B_s^H\|_{L^p(\Omega)}
=C_{p,H,d}\Delta^H.
\]
Taking the $L^p(\Omega)$ norm in
\eqref{eq:local-young-increment}, using H\"older's inequality,
Lemma \ref{lem:slow-holder-moments}, and
\eqref{eq:local-fbm-holder-scaling}, we obtain
\begin{align*}
\left\|
\int_s^t\sigma(X_u^\varepsilon)\,dB_u^H
\right\|_{L^p(\Omega)}
\le &C\Delta^H+
C\Delta^{2\beta}
\|[X^\varepsilon]_{\beta;[0,T]}\|_{L^{2p}(\Omega)}
\|[B^H]_{\beta;[s,t]}\|_{L^{2p}(\Omega)}\\
\le& C\left(\Delta^H+\Delta^{H+\beta}\right)\\
\le &C_{p,T,H,\beta}\Delta^H.
\end{align*}
In particular,
\begin{equation}\label{eq:young-integral-moment}
J_2\le C_{p,T,H,\beta}\Delta^{pH}.
\end{equation}
Thus, \eqref{eq:slow-time-increment} follows from \eqref{J1est} and \eqref{eq:young-integral-moment}.

For the fast component, write
\[
Y_t^\varepsilon-Y_s^\varepsilon
=
\frac1\varepsilon
\int_s^t f(X_u^\varepsilon,Y_u^\varepsilon)\,du
+
\frac1{\sqrt\varepsilon}
\int_s^t g(X_u^\varepsilon,Y_u^\varepsilon)\,dW_u.
\]
The drift term satisfies
\begin{align*}
\mathbb E\left|
\frac1\varepsilon
\int_s^t f(X_u^\varepsilon,Y_u^\varepsilon)\,du
\right|^p
\le&
\varepsilon^{-p}\Delta^{p-1}
\int_s^t
\mathbb E|f(X_u^\varepsilon,Y_u^\varepsilon)|^p\,du\\
\le& C\varepsilon^{-p}\Delta^p.
\end{align*}
For the martingale term, the Burkholder--Davis--Gundy's
inequality and H\"older's inequality yield
\begin{align*}
\mathbb E\left|
\frac1{\sqrt\varepsilon}
\int_s^t g(X_u^\varepsilon,Y_u^\varepsilon)\,dW_u
\right|^p
\le&
C_p\varepsilon^{-p/2}
\mathbb E\left(
\int_s^t\|g(X_u^\varepsilon,Y_u^\varepsilon)\|^2\,du
\right)^{p/2}\\
\le&
C_p\varepsilon^{-p/2}\Delta^{p/2-1}
\int_s^t
\mathbb E\|g(X_u^\varepsilon,Y_u^\varepsilon)\|^p\,du\\
\le &C\varepsilon^{-p/2}\Delta^{p/2}.
\end{align*}
In conclusion,  \eqref{eq:fast-time-increment} has been proved.
\end{proof}

\begin{remark}\label{remark1}
Fix $\frac12<\alpha<H$. From Lemma \ref{lem:uniform-moments} and Lemma \ref{lem:time-increments}, we have the following estimates:
\begin{equation}\label{eq:slow-increments}
\|X_t^\varepsilon-X_s^\varepsilon\|_{L^q}
+\|\bar X_t-\bar X_s\|_{L^q}
\le C_q|t-s|^\alpha,
\end{equation}
and
\begin{equation}\label{eq:fast-increments}
\|Y_t^\varepsilon-Y_s^\varepsilon\|_{L^q}
\le C_q\min\left\{
1,\frac{|t-s|^{1/2}}{\sqrt{\varepsilon}}
\right\}.
\end{equation}

The estimate \eqref{eq:fast-increments} follows from
\eqref{4e2} and the standard increment estimate
\[
\|Y_t^\varepsilon-Y_s^\varepsilon\|_{L^q}
\le C_q\left(
\frac{|t-s|}{\varepsilon}
+\frac{|t-s|^{1/2}}{\sqrt{\varepsilon}}
\right).
\]
Indeed, for $|t-s|\le\varepsilon$, the first term on the
right-hand side is bounded by the second one, whereas for
$|t-s|>\varepsilon$ one uses the uniform moment bound \eqref{4e2}.
\end{remark}

We present the regularity estimations for the solution of Poisson equation which is similar to \cite[Proposition 4.1]{RocknerSunXie2021} and the proof is omitted here.
\begin{proposition}\label{4poiprop}
Assume the conditions \textup{\textbf{A1}-\textbf{A3}} hold. Define
\begin{equation*}
\Phi(x,y):=\int_{0}^{\infty}\left(\tilde{\mathbb{E}}\left[b(x,Y_{s}^{x,y})\right]-\bar{b}(x)\right)ds,
\end{equation*}
where $\tilde{\mathbb{E}}$ is the expectation with respect to $\tilde{\mathbb{P}}$, $Y_{s}^{x,y}$ is the solution of frozen equation \eqref{frozeneq}. Then $\Phi(x,y)\in\mathscr{C}^{2,2}(\mathbb{R}^{n}\times\mathbb{R}^{m}, \mathbb{R}^{n})$ is the solution of the following Poisson equation:
\begin{equation*}
-\mathscr{L}_{2}(x)\Phi(x,y)=b(x,y)-\bar{b}(x),
\end{equation*}
where $\Phi(x,y)=\left(\Phi_{1}(x,y),...,\Phi_{n}(x,y)\right)$,
\begin{equation*}
\mathscr{L}_{2}(x)\Phi(x,y):=\left(\mathscr{L}_{2}(x)\Phi_{1}(x,y),...,\mathscr{L}_{2}(x)\Phi_{n}(x,y)\right),
\end{equation*}
and for any $k=1,...,n$,
\begin{equation*}
\mathscr{L}_{2}(x)\Phi_{k}(x,y):=\left<f(x,y),\partial_{y}\Phi_{k}(x,y)\right>+\frac{1}{2}Tr\left[gg^{*}(x,y)\partial_{yy}^{2}\Phi_{k}(x,y)\right].
\end{equation*}
Moreover,
\begin{equation}\label{4poibound}
\max\left\{|\Phi(x,y)|, \|\partial_{x}\Phi(x,y)\|, \|\partial_{y}\Phi(x,y)\|, \|\partial_{xx}^{2}\Phi(x,y)\|, \|\partial_{xy}^{2}\Phi(x,y)\|\right\}\leq C(1+|x|+|y|).
\end{equation}
\end{proposition}

Next, we apply the sewing lemma in $L^p(\Omega)$ to obtain quantitative increment estimates for the Young integral.
\begin{lemma}
\label{lem:lp-young}
Let $p\ge1$ and $\eta\in(0,1)$ satisfy $\eta+H>1$.
Suppose that a process $F$ satisfies
\[
\sup_{u\in[0,T]}\|F_u\|_{L^{2p}}\le A,
\qquad
\|F_v-F_u\|_{L^{2p}}\le D|v-u|^\eta.
\]
Assume also that $\int F\,dB^H$ exists as a Young integral.
Then, for $0\le s<t\le T$,
\begin{equation}\label{eq:lp-young}
\left\|\int_s^tF_u\,dB_u^H\right\|_{L^p}
\le C_{p,H,\eta}
\left(A|t-s|^H+D|t-s|^{H+\eta}\right).
\end{equation}
\end{lemma}

\begin{proof}
Set
\[
A_{u,v}:=F_u(B_v^H-B_u^H).
\]
For $u<r<v$,
\[
A_{u,v}-A_{u,r}-A_{r,v}
=(F_u-F_r)(B_v^H-B_r^H).
\]
By H\"older's inequality and the Gaussian increment estimate
for fractional Brownian motion,
\[
\begin{aligned}
\|A_{u,v}-A_{u,r}-A_{r,v}\|_{L^p}
&\le
\|F_u-F_r\|_{L^{2p}}
\|B_v^H-B_r^H\|_{L^{2p}}\\
&\le C_pD|r-u|^\eta|v-r|^H\\
&\le C_pD|v-u|^{\eta+H}.
\end{aligned}
\]
Since $\eta+H>1$, the sewing lemma in the Banach space $L^p$ (see e.g. \cite[Lemma~4.2]{FrizHairer2020})
yields that the  limit
\begin{align*}
    I_{s,t}
\overset{def}{=}
\lim_{|\mathcal{P}|\to0}
\sum_{[u,v]\in\mathcal{P}}A_{u,v},
\end{align*}
 exists  in  $L^p$  , with $\mathcal{P}$ taking values in partitions of $[s,t]$, and
\begin{equation*}
    \|I_{s,t}-A_{s,t}\|_{L^p}\le C_{p,H,\eta}D|t-s|^{H+\eta}.
\end{equation*}
Since the same Riemann sums converge almost surely to the
Young integral, uniqueness of the limit in probability yields
\[
I_{s,t}=\int_s^t F_u\,dB_u^H
\quad\text{almost surely}.
\]
Thus, we obtain
\[
\left\|
\int_s^tF_u\,dB_u^H-F_s(B_t^H-B_s^H)
\right\|_{L^p}
\le C_{p,H,\eta}D|t-s|^{H+\eta}.
\]
Then combining with
\[
\|F_s(B_t^H-B_s^H)\|_{L^p}
\le C_pA|t-s|^H,
\]
 \eqref{eq:lp-young} is proved.
\end{proof}

The following proposition is the key to proving our main result. It describes stability of Young equations under additive perturbations. When using it, we will take $U-v$ to be $X^\varepsilon-\bar{X}$.
\begin{proposition}
\label{lem:young-stability}
Let $T>0$, $\alpha\in(1/2,1)$, and
$\beta\in(1-\alpha,\alpha)$.
Suppose that $a:\mathbb R^n\to\mathbb R^n$ is globally
Lipschitz and
$\sigma\in C_b^2(\mathbb R^n;\mathbb R^{n\times d})$.
More precisely, assume that there exist constants $L,M>0$
such that
\[
|a(x)-a(y)|\le L|x-y|,
\qquad x,y\in\mathbb R^n,
\]
and
\[
\sup_{x\in\mathbb R^n}
\left(
\|\sigma(x)\|+\|D\sigma(x)\|+\|D^2\sigma(x)\|
\right)\le M.
\]

Fix $x\in\mathbb R^n$ and
$w\in C^\alpha([0,T];\mathbb R^d)$.
Let $v\in C^\alpha([0,T];\mathbb R^n)$ solve
\[
v_t
=x+\int_0^t a(v_s)\,ds
  +\int_0^t\sigma(v_s)\,dw_s.
\]
For any $r\in C^\beta([0,T];\mathbb R^n)$ with $r_0=0$,
let $U\in C^\beta([0,T];\mathbb R^n)$ be a solution of
\[
U_t
=x+\int_0^t a(U_s)\,ds
  +\int_0^t\sigma(U_s)\,dw_s+r_t.
\]
All integrals with respect to $w$ are understood in the
Young sense.

Then there exists a constant
$C=C(\alpha,\beta,T,|x|,|a(0)|,L,M)>0$,
independent of $w$ and $r$, such that
\begin{equation}\label{eq:deterministic-young-stability}
\|U-v\|_{C^\beta([0,T])}
\le
C\exp\left\{
C\left(1+[w]_{\alpha;[0,T]}^{1/\alpha}\right)
\right\}
\|r\|_{C^\beta([0,T])}.
\end{equation}
In particular, let $w=B^H$ be a fractional Brownian motion
with Hurst parameter $H\in(1/2,1)$, and choose
$\alpha\in(1/2,H)$.
Then there exists a nonnegative random variable $K$,
depending only on $B^H$ and the fixed parameters above,
such that
\begin{equation}\label{eq:random-young-stability}
\|U-v\|_{C^\beta([0,T])}
\le K\|r\|_{C^\beta([0,T])}
\qquad\text{almost surely},
\end{equation}
and
\begin{equation}\label{eq:young-stability-K-moments}
\mathbb E K^q<\infty
\qquad\text{for every }q\in[1,\infty).
\end{equation}
The same random variable $K$ can be used for any family
of perturbations $r^\varepsilon$; in particular, it is
independent of $\varepsilon$.
    \end{proposition}
\begin{proof}
We first prove the pathwise estimate. Throughout the proof,
$C$ denotes a positive constant depending only on the
parameters specified in the statement, whose value may
change from line to line. Write
\[
W:=[w]_{\alpha;[0,T]}.
\]

\medskip
\noindent\emph{Step 1: Estimates for the solution $v$.}

Let $I=[u,u+\ell]\subset[0,T]$, and set
\[
A_I:=\sup_{t\in I}|a(v_t)|.
\]
By the Young--Loeve inequality (see e.g. \cite[Section 4.1]{FrizHairer2020}), for $s<t$ in $I$,
\[
\begin{aligned}
|v_t-v_s|
\le&\int_s^t|a(v_u)|\,du+
|\sigma(v_s)(w_t-w_s)|+
C_\alpha
[\sigma(v)]_{\alpha;[s,t]}
[w]_{\alpha;[s,t]}(t-s)^{2\alpha}\\
\le &A_I(t-s)+MW(t-s)^\alpha
+C W[v]_{\alpha;I}(t-s)^{2\alpha}.
\end{aligned}
\]
Consequently,
\[
[v]_{\alpha;I}
\le A_I\ell^{1-\alpha}+MW
   +CW\ell^\alpha[v]_{\alpha;I}.
\]
Whenever $CW\ell^\alpha\le1/2$, absorption gives
\begin{equation}\label{eq:stability-reference-local}
[v]_{\alpha;I}
\le C\bigl(A_I\ell^{1-\alpha}+W\bigr).
\end{equation}
Since $a$ is globally Lipschitz,
\[
A_I\le |a(0)|+L\|v\|_{\infty;I}.
\]
It follows that
\[
\|v\|_{\infty;I}
\le |v_u|
   +C\ell\bigl(|a(0)|+L\|v\|_{\infty;I}\bigr)
   +CW\ell^\alpha.
\]
Taking $\ell$ sufficiently small that $CL\ell\le1/2$,
we obtain
\begin{equation}\label{eq:stability-reference-recursion}
\|v\|_{\infty;I}
\le (1+C\ell)|v_u|+C\ell+CW\ell^\alpha.
\end{equation}

Choose a sufficiently small deterministic constant $c_0>0$,
and define
\[
N_0:=\left\lceil
\frac{T(1+W^{1/\alpha})}{c_0}
\right\rceil,
\qquad
\ell_0:=\frac{T}{N_0}.
\]
The constant $c_0$ can be chosen so that the preceding
absorption conditions hold on every interval of length
$\ell_0$.
Iterating \eqref{eq:stability-reference-recursion} over the
uniform partition of $[0,T]$ yields
\[
\begin{aligned}
\|v\|_{\infty;[0,T]}
\le C_T\bigl(|x|+N_0\ell_0+N_0W\ell_0^\alpha\bigr)
\le C\bigl(1+W\ell_0^{\alpha-1}\bigr).
\end{aligned}
\]
Here we used
\[
(1+C\ell_0)^{N_0}\le e^{CT}.
\]
Moreover,
\[
\ell_0^{-1}
=\frac{N_0}{T}
\le \frac{1+W^{1/\alpha}}{c_0}+\frac1T,
\]
and hence
\[
W\ell_0^{\alpha-1}
\le C W(1+W^{1/\alpha})^{1-\alpha}
\le C(1+W^{1/\alpha}).
\]
Therefore,
\begin{equation}\label{eq:stability-reference-global}
\|v\|_{\infty;[0,T]}
+\sup_{t\in[0,T]}|a(v_t)|
\le C(1+W^{1/\alpha}).
\end{equation}
In particular, writing
\[
A:=\sup_{t\in[0,T]}|a(v_t)|,
\]
we infer from \eqref{eq:stability-reference-local} that
\begin{equation}\label{eq:stability-reference-holder}
[v]_{\alpha;I}
\le C\bigl(A\ell^{1-\alpha}+W\bigr)
\end{equation}
on every interval $I$ of length $\ell$ satisfying
$CW\ell^\alpha\le1/2$.

\medskip
\noindent\emph{Step 2: A local estimate for the difference.}

Set
\[
z:=U-v,
\qquad
Q_t:=\sigma(U_t)-\sigma(v_t).
\]
The boundedness of $D\sigma$ implies
\[
|Q_t|\le C|z_t|.
\]
Furthermore,
\[
\begin{aligned}
Q_t-Q_s
=\sigma(v_t+z_t)-\sigma(v_t+z_s)
+\bigl[\sigma(v_t+z_s)-\sigma(v_t)\bigr]
-\bigl[\sigma(v_s+z_s)-\sigma(v_s)\bigr].
\end{aligned}
\]
For a fixed vector $\zeta$, the function
\[
G_\zeta(x):=\sigma(x+\zeta)-\sigma(x)
\]
satisfies
\[
\|DG_\zeta(x)\|
\le \|D^2\sigma\|_\infty|\zeta|.
\]
Consequently,
\begin{equation}\label{eq:stability-Q-difference}
|Q_t-Q_s|
\le C|z_t-z_s|+C|z_s|\,|v_t-v_s|.
\end{equation}

Fix an interval $I=[u,u+\ell]$, and write
\[
S_I:=\|z\|_{\infty;I},
\qquad
H_I:=[z]_{\beta;I},
\qquad
R:=[r]_{\beta;[0,T]}.
\]
Since $\beta<\alpha$, \eqref{eq:stability-Q-difference} gives
\begin{equation}\label{eq:stability-Q-local}
\|Q\|_{\infty;I}\le CS_I,
\qquad
[Q]_{\beta;I}
\le CH_I+CS_I[v]_{\alpha;I}\ell^{\alpha-\beta}.
\end{equation}

Subtracting the two equations, we obtain, for $s<t$ in $I$,
\[
z_t-z_s
=r_t-r_s
+\int_s^t\bigl[a(U_\tau)-a(v_\tau)\bigr]\,d\tau
+\int_s^tQ_\tau\,dw_\tau.
\]
By the Lipschitz continuity of $a$, the Young--Loeve
inequality, and \eqref{eq:stability-Q-local},
\[
\begin{aligned}
|z_t-z_s|
\le{}&
R(t-s)^\beta+LS_I(t-s)+CWS_I(t-s)^\alpha\\
&+CW\left(
H_I+S_I[v]_{\alpha;I}\ell^{\alpha-\beta}
\right)(t-s)^{\alpha+\beta}.
\end{aligned}
\]
Dividing by $(t-s)^\beta$ and taking the supremum gives
\[
\begin{aligned}
H_I\le
R+L\ell^{1-\beta}S_I
+CW\ell^{\alpha-\beta}S_I
+CW\ell^\alpha H_I
+CW[v]_{\alpha;I}\ell^{2\alpha-\beta}S_I.
\end{aligned}
\]
If $CW\ell^\alpha\le1/2$, we can absorb the term involving
$H_I$ on the right. Multiplying the resulting inequality
by $\ell^\beta$ and using
\eqref{eq:stability-reference-holder}, we obtain
\begin{equation}\label{eq:stability-local-absorption}
\ell^\beta H_I
\le
2\ell^\beta R
+C\left(
L\ell+W\ell^\alpha
+WA\ell^{1+\alpha}
+W^2\ell^{2\alpha}
\right)S_I.
\end{equation}

\medskip
\noindent\emph{Step 3: Choice of the partition and iteration.}

Define
\[
D:=1+W^{1/\alpha}+A.
\]
Choose a sufficiently small deterministic constant $c>0$,
and let
\[
N:=\left\lceil\frac{TD}{c}\right\rceil,
\qquad
\ell:=\frac{T}{N},
\qquad
t_j:=j\ell,\quad j=0,\ldots,N.
\]
Then $\ell\le c/D$. Since $W\le D^\alpha$ and $A\le D$,
\[
L\ell\le Lc,\qquad
W\ell^\alpha\le c^\alpha,\qquad
WA\ell^{1+\alpha}\le c^{1+\alpha},\qquad
W^2\ell^{2\alpha}\le c^{2\alpha}.
\]
Thus $c$ can be chosen independently of $w$ and $r$
so that all preceding absorption conditions hold and
\eqref{eq:stability-local-absorption} reduces to
\begin{equation}\label{eq:stability-local-final}
\ell^\beta H_I
\le 2\ell^\beta R+\frac12S_I
\end{equation}
on each interval $I=[t_j,t_{j+1}]$.

Since
\[
S_I\le |z_{t_j}|+\ell^\beta H_I,
\]
it follows from \eqref{eq:stability-local-final} that
\begin{equation}\label{eq:stability-difference-recursion}
S_I\le 2|z_{t_j}|+4\ell^\beta R.
\end{equation}
Using $z_0=0$ and iterating
\eqref{eq:stability-difference-recursion}, we obtain
\begin{equation}\label{eq:stability-sup-difference}
\|z\|_{\infty;[0,T]}
\le C2^N\ell^\beta R.
\end{equation}
Substitution into \eqref{eq:stability-local-final} also gives
\begin{equation}\label{eq:stability-local-holder-final}
[z]_{\beta;[t_j,t_{j+1}]}
\le C2^N R,
\qquad j=0,\ldots,N-1.
\end{equation}

To estimate the global H\"older seminorm, first consider
$s<t$ with $t-s\ge\ell$. By
\eqref{eq:stability-sup-difference},
\[
\frac{|z_t-z_s|}{|t-s|^\beta}
\le 2\ell^{-\beta}\|z\|_{\infty;[0,T]}
\le C2^N R.
\]
If $t-s<\ell$, the points $s$ and $t$ lie either in the same
partition interval or in two adjacent intervals.
In the latter case, splitting the increment at their common
endpoint and using
\eqref{eq:stability-local-holder-final} yields
\[
|z_t-z_s|
\le C2^N R
\bigl((t-t_j)^\beta+(t_j-s)^\beta\bigr)
\le C2^N R(t-s)^\beta.
\]
Therefore,
\[
[z]_{\beta;[0,T]}\le C2^N R.
\]
Since $z_0=0$,
\[
\|z\|_{C^\beta([0,T])}
\le (1+T^\beta)[z]_{\beta;[0,T]}
\le C_T2^N R.
\]
Finally, \eqref{eq:stability-reference-global} implies
\[
N\le 1+\frac{TD}{c}
\le C(1+W^{1/\alpha}).
\]
Consequently,
\[
\|U-v\|_{C^\beta([0,T])}
\le
C\exp\left\{C(1+W^{1/\alpha})\right\}
\|r\|_{C^\beta([0,T])},
\]
which proves \eqref{eq:deterministic-young-stability}.

\medskip
\noindent\emph{Step 4: Fractional Brownian driving signals.}

Let $w=B^H$ and $\alpha\in(1/2,H)$. Define
\[
K:=
C\exp\left\{
C\left(1+[B^H]_{\alpha;[0,T]}^{1/\alpha}\right)
\right\}.
\]
The pathwise estimate immediately gives
\eqref{eq:random-young-stability}.
In particular, the same $K$ applies to every perturbation
for which the corresponding Young solution exists.

By Gaussian exponential integrability, there exists
$\lambda_0>0$ such that
\[
\mathbb E\exp\left\{
\lambda_0[B^H]_{\alpha;[0,T]}^2
\right\}<\infty.
\]
Since $1/\alpha<2$, for every finite $q\ge1$ there exists
a constant $C_q'>0$ such that
\[
qC u^{1/\alpha}\le \lambda_0u^2+C_q',
\qquad u\ge0.
\]
It follows that
\[
\mathbb E K^q
\le
C_q\mathbb E\exp\left\{
\lambda_0[B^H]_{\alpha;[0,T]}^2
\right\}<\infty,
\]
proving \eqref{eq:young-stability-K-moments}.
\end{proof}

Now, we are ready to prove our main result Theorem \ref{mixAPmain}.
\begin{proof}
Define
\[
Z_t^\varepsilon:=X_t^\varepsilon-\bar X_t
\]
and
\begin{equation}\label{eq:corrector-remainder}
R_t^\varepsilon
:=
\int_0^t
\bigl[b(X_u^\varepsilon,Y_u^\varepsilon)
      -\bar b(X_u^\varepsilon)\bigr]\,du.
\end{equation}

First, we derive an increment estimate for $R^\varepsilon$. Fix $0\le s<t\le T$ and write $h=t-s$.
Applying the mixed It\^o--Young formula (see e.g. \cite{YangXu2026}) to
$\Phi(X_t^\varepsilon,Y_t^\varepsilon)$ gives
\begin{equation}\label{eq:poisson-decomposition}
\begin{aligned}
R_t^\varepsilon-R_s^\varepsilon
={}&-\varepsilon
\bigl[
\Phi(X_t^\varepsilon,Y_t^\varepsilon)
-\Phi(X_s^\varepsilon,Y_s^\varepsilon)
\bigr]\\
&+\varepsilon\int_s^t
D_x\Phi(X_u^\varepsilon,Y_u^\varepsilon)
b(X_u^\varepsilon,Y_u^\varepsilon)\,du\\
&+\varepsilon\int_s^tF_u^\varepsilon\,dB_u^H
+\sqrt{\varepsilon}\int_s^tG_u^\varepsilon\,dW_u,
\end{aligned}
\end{equation}
where
\[
F_u^\varepsilon
:=D_x\Phi(X_u^\varepsilon,Y_u^\varepsilon)
  \sigma(X_u^\varepsilon),
\qquad
G_u^\varepsilon
:=D_y\Phi(X_u^\varepsilon,Y_u^\varepsilon)
  g(X_u^\varepsilon,Y_u^\varepsilon).
\]
There is no second-order correction in the slow variable and
no mixed quadratic-variation term, since the slow paths have
H\"older regularity greater than $1/2$.

By the mean value formula, \eqref{4poibound}, Lemma \ref{lem:uniform-moments}, Remark \ref{remark1} and
H\"older's inequality,
\begin{align*}
&\|\Phi(X_t^\varepsilon,Y_t^\varepsilon)
     -\Phi(X_s^\varepsilon,Y_s^\varepsilon)\|_{L^q}\\
=&\Bigg\|
\int_0^1
\Big[
D_x\Phi\bigl(X_s^\varepsilon+\theta(X_t^\varepsilon-X_s^\varepsilon),
             Y_s^\varepsilon+\theta(Y_t^\varepsilon-Y_s^\varepsilon)\bigr)
             (X_t^\varepsilon-X_s^\varepsilon)\\
&
+D_y\Phi\bigl(X_s^\varepsilon+\theta(X_t^\varepsilon-X_s^\varepsilon),
              Y_s^\varepsilon+\theta(Y_t^\varepsilon-Y_s^\varepsilon)\bigr)
              (Y_t^\varepsilon-Y_s^\varepsilon)
\Big]\,d\theta
\Bigg\|_{L^q}\\
\le &C\Big\|
\bigl(1+|X_s^\varepsilon|+|X_t^\varepsilon|
       +|Y_s^\varepsilon|+|Y_t^\varepsilon|\bigr)
\bigl(|X_t^\varepsilon-X_s^\varepsilon|
      +|Y_t^\varepsilon-Y_s^\varepsilon|\bigr)
\Big\|_{L^q}\\
\le &C
\bigl\|1+|X_s^\varepsilon|+|X_t^\varepsilon|
         +|Y_s^\varepsilon|+|Y_t^\varepsilon|\bigr\|_{L^{2q}}
\Big(
\|X_t^\varepsilon-X_s^\varepsilon\|_{L^{2q}}
+\|Y_t^\varepsilon-Y_s^\varepsilon\|_{L^{2q}}
\Big)\\
\le & C_q\Big(
\|X_t^\varepsilon-X_s^\varepsilon\|_{L^{2q}}
+\|Y_t^\varepsilon-Y_s^\varepsilon\|_{L^{2q}}
\Big)\\
\le &C_q\left(
h^\alpha+
\min\{1,\varepsilon^{-1/2}h^{1/2}\}
\right).
\end{align*}

Consequently,
\begin{equation}\label{eq:corrector-boundary}
\begin{aligned}
\varepsilon
\|\Phi(X_t^\varepsilon,Y_t^\varepsilon)
-\Phi(X_s^\varepsilon,Y_s^\varepsilon)\|_{L^q}\le C_{q,T}\sqrt{\varepsilon}\,h^{1/2}.
\end{aligned}
\end{equation}
Indeed,
\[
\varepsilon\min\{1,\varepsilon^{-1/2}h^{1/2}\}
\le\sqrt{\varepsilon}\,h^{1/2},
\]
and $\varepsilon h^\alpha
\le C_T\sqrt{\varepsilon}\,h^{1/2}$.

The growth bounds and Lemma \ref{lem:uniform-moments} also imply
\begin{equation}\label{eq:corrector-drift}
\left\|
\varepsilon\int_s^t
D_x\Phi(X_u^\varepsilon,Y_u^\varepsilon)
b(X_u^\varepsilon,Y_u^\varepsilon)\,du
\right\|_{L^q}
\le C_q\varepsilon h.
\end{equation}
Similarly,
\[
\sup_{u\in[0,T]}\|G_u^\varepsilon\|_{L^q}\le C_q,
\]
and the Burkholder--Davis--Gundy's  inequality yields
\begin{equation}\label{eq:corrector-martingale}
\left\|
\sqrt{\varepsilon}\int_s^tG_u^\varepsilon\,dW_u
\right\|_{L^q}
\le C_q\sqrt{\varepsilon}\,h^{1/2}.
\end{equation}

Now, we pay attention to estimate the fractional-noise term.
\eqref{4poibound} and $\sigma\in C_b^2$ imply
\[
\sup_{u\in[0,T]}\|F_u^\varepsilon\|_{L^{2q}}\le C_q
\]
and
\begin{equation}\label{eq:F-increments}
\begin{aligned}
\|F_v^\varepsilon-F_u^\varepsilon\|_{L^{2q}}
&\le C_q\left(
|v-u|^\alpha+
\min\{1,\varepsilon^{-1/2}|v-u|^{1/2}\}
\right)\\
&\le C_{q,T}\varepsilon^{-1/2}|v-u|^{1/2}.
\end{aligned}
\end{equation}
For each fixed $\varepsilon$, the local regularity of $\Phi$
and the path regularity of $(X^\varepsilon,Y^\varepsilon)$
ensure that the corresponding Young integral exists.
Applying Lemma~\ref{lem:lp-young} with $\eta=1/2$, we obtain
\begin{equation}\label{eq:corrector-fbm}
\begin{aligned}
\left\|
\varepsilon\int_s^tF_u^\varepsilon\,dB_u^H
\right\|_{L^q}
&\le C_q\left(
\varepsilon h^H+\sqrt{\varepsilon}\,h^{H+1/2}
\right)\\
&\le C_{q,T}\sqrt{\varepsilon}\,h^{1/2}.
\end{aligned}
\end{equation}

Combining
\eqref{eq:poisson-decomposition}--\eqref{eq:corrector-fbm},
and using $\varepsilon h\le C_T\sqrt{\varepsilon}\,h^{1/2}$,
gives
\begin{equation}\label{eq:R-increment-bound}
\|R_t^\varepsilon-R_s^\varepsilon\|_{L^q}
\le C_q\sqrt{\varepsilon}\,|t-s|^{1/2}
\end{equation}
for every finite $q\ge2$.

Now, we are ready to prove \eqref{mixAPre}. Fix $\alpha\in(1/2,H)$  and $1-\alpha<\beta<\frac12$. Since $R_0^\varepsilon=0$, the quantitative Kolmogorov continuity estimate applied to \eqref{eq:R-increment-bound}
implies
\begin{equation}\label{eq:R-holder-bound}
\mathbb E
\|R^\varepsilon\|_{C^\beta([0,T])}^q
\le C_q\varepsilon^{q/2}
\end{equation}
for every finite $q\ge2$.
More precisely, for a given $q$, choose a finite $m\ge q$
such that
\[
\beta<\frac12-\frac1m,
\]
apply the estimate at moment order $m$, and then use the
embedding $L^m\subset L^q$ on the underlying probability space.

By \eqref{eq:corrector-remainder},
\[
X_t^\varepsilon
=x_0+\int_0^t\bar b(X_u^\varepsilon)\,du
  +\int_0^t\sigma(X_u^\varepsilon)\,dB_u^H
  +R_t^\varepsilon.
\]
Thus \eqref{eq:random-young-stability} gives
\[
\|Z^\varepsilon\|_{C^\beta([0,T])}
\le K\|R^\varepsilon\|_{C^\beta([0,T])}.
\]
By H\"older's inequality,
\eqref{eq:young-stability-K-moments}, and
\eqref{eq:R-holder-bound},
\begin{equation*}
\begin{aligned}
\mathbb E\|Z^\varepsilon\|_{C^\beta([0,T])}^q
\le
\bigl(\mathbb EK^{2q}\bigr)^{1/2}
\left(
\mathbb E\|R^\varepsilon\|_{C^\beta([0,T])}^{2q}
\right)^{1/2}
\le C_q\varepsilon^{q/2}.
\end{aligned}
\end{equation*}
Let $\theta\in(0,1/2)$ and choose
\[
\max\{\theta,1-\alpha\}<\beta<\frac12.
\]
By the continuous embedding
$C^\beta([0,T])\hookrightarrow C^\theta([0,T])$,
\[
\begin{aligned}
\mathbb E
\|X^\varepsilon-\bar X\|_{C^\theta([0,T])}^{q}
\le C_{\theta,\beta,T}\,
\mathbb E
\|X^\varepsilon-\bar X\|_{C^\beta([0,T])}^{q}
\le C_{q,\theta,T}\varepsilon^{q/2},
\end{aligned}
\]
where the constants are independent of $\varepsilon\in(0,1)$.
Thus, the slow component converges strongly to the averaged
process in $L^q(\Omega;C^\theta([0,T]))$ with order $1/2$
for every $\theta\in(0,1/2)$. The proof is completed.

\end{proof}

\section*{Acknowledgements}

This work was supported by the Hainan Provincial Natural Science Foundation of China (Grant No. pending).

%
%
\bibliographystyle{splncs04}
\bibliography{Mix1ref}

\end{document}